%% file: main.tex
\documentclass[reqno,12pt]{amsart}

\input{preamble.tex}

\title[Pre-period independence of PICF expansions]{Pre-period independence of periodic integer continued fraction expansions of $\sqrt{m}$}

\author{Hyuga Yoshizaki}
\address{H. Yoshizaki Department of Mathematics, Faculty of Science and Technology, Tokyo University of Science; 2641 Yamazaki, Noda-shi, Chiba, Japan}
\email{yoshizaki.hyuga@gmail.com}

\subjclass[2020]{primary 	11A55; 
	secondary
		11J70.  
}
\keywords{periodic continued fractions,
Farey graph,
PCF varieties.
}

\date{\today}

\begin{document}
\maketitle
\begin{abstract}
    We prove that, for a positive non-square integer $m$, the existence of a periodic integer continued fraction expansion of $\sqrt{m}$ with pre-period length $N$ and period length $\ell$ does not depend on $N$,
    provided that zero partial quotients are allowed.
    As a corollary, we confirm a conjecture of Kanamura and the author.
    For period lengths at most three, we moreover prove the same independence without allowing zero partial quotients.
    The proof combines the PCF varieties of Brock, Elkies and Jordan with paths in the Farey graph.
\end{abstract}

\section{Introduction}
Every irrational real number has a unique regular continued fraction
expansion, and by Lagrange's theorem this expansion is eventually periodic
exactly when the number is a quadratic irrational. If arbitrary integer
partial quotients are allowed, uniqueness is lost: a quadratic irrational
admits many \emph{periodic integer continued fraction} (PICF) expansions,
with various pre-periods and periods. For example,
\[
  \sqrt{2}
  = [1,\overline{2}]
  = [-1,\overline{1,-2,1}]
  = [\overline{3,-1,2}]
  = [\overline{1,4,-1,2}]
  = \cdots .
\]
Here and throughout, $[c_1,...,c_n]$ denotes
\begin{equation*}
    c_1+\cfrac{1}{c_2+\cfrac{1}{\ddots+\cfrac{1}{c_n}}}
\end{equation*}
with the conventions $1/0=\infty$, $1/\infty=0$, and $a+\infty=\infty$ ($a \in \R$), and $[c_1,c_2,\dots]$ denotes the limit of $[c_1,...,c_n]$ as $n\to \infty$.


Integer continued fractions (ICFs) have been studied from two rather different
points of view. On the geometric side, an integer continued fraction can be
regarded as a path in the Farey graph, whose vertices are
$\mathbb{Q}\cup\{\infty\}$ (see~\cite{BHS}, \cite{BeardonShort}); this viewpoint was used by
Short and Stanier~\cite{ShortStainer} to give necessary and sufficient conditions for
the convergence of integer continued fractions.
On the algebraic side, Brock, Elkies and Jordan~\cite{BrockElkiesJordan2021} introduced
\emph{PCF varieties}, whose integral points parametrize periodic continued
fractions with a prescribed quadratic irrational value, and studied them
over rings of $S$-integers.

For positive integers $N$ and $\ell$, we say that a PICF expansion
$[b_1,\dots,b_N,\overline{a_1,\dots,a_\ell}]$ is of \emph{$(N,\ell)$-type},
and that it is \emph{non-degenerate} if $b_2\cdots b_N a_1\cdots a_\ell\neq 0$.
For a positive non-square integer $m$, we consider whether $\sqrt{m}$ admits
such an expansion, and set
\begin{align*}
  \mathcal{M}_{N,\ell}
  &= \{\, m \mid \sqrt{m} \text{ has an $(N,\ell)$-type PICF expansion} \,\},\\
  \mathcal{M}^{*}_{N,\ell}
  &= \{\, m \mid \sqrt{m} \text{ has a non-degenerate $(N,\ell)$-type PICF expansion} \,\},
\end{align*}
where $m$ runs over positive non-square integers.
Using PCF varieties, Kanamura and the author~\cite{KanamuraYoshizaki} studied how these sets
depend on the length $N$ of the pre-period, and proposed the following
conjecture.

\begin{conjecture}[{\cite[Section 5.2]{KanamuraYoshizaki}}]\label{MainConjecture}
For every positive integer $N$, we have
$\mathcal{M}^{*}_{1,1} = \mathcal{M}^{*}_{N,1}$.
\end{conjecture}

In this article, we show that, once degenerate expansions are admitted, the
length of the pre-period plays no role at all.

\begin{theorem}\label{thm:main:1}
For all positive integers $N$ and $\ell$, we have
$\mathcal{M}_{1,\ell} = \mathcal{M}_{N,\ell}$.
\end{theorem}
The idea of the proof is to combine the two viewpoints above.
Using the PCF variety, we reduce Theorem~\ref{thm:main:1} to finding a short path from $\infty$ to a certain rational number in the Farey graph, and we construct such a path by modifying the bi-infinite path given by the convergents of the original expansion.

By \cref{thm:main:1}, we have the following.
\begin{corollary}\label{cor:main:1}
    \cref{MainConjecture} is true.
\end{corollary}
\begin{proof}
Repeating the period shows
$\mathcal{M}^{*}_{1,1}\subset\mathcal{M}^{*}_{N,1}$.
Conversely, since $[b,\overline{0}]$ diverges, we have
$\mathcal{M}^{*}_{1,1}=\mathcal{M}_{1,1}$, and hence
$\mathcal{M}^{*}_{N,1}\subset\mathcal{M}_{N,1}=\mathcal{M}_{1,1}
=\mathcal{M}^{*}_{1,1}$ by \cref{thm:main:1}.
\end{proof}

For $\ell\leq 3$, a closer analysis shows that zero partial quotients can always be avoided.
\begin{theorem}\label{thm:main:2}
    Let $\ell\leq 3$.
    If $\sqrt{m}$ has an $(N,\ell)$-type PICF expansion for some $N$, then it has a non-degenerate $(1,\ell)$-type PICF expansion.
    In particular, $\mathcal{M}^*_{1,\ell}=\mathcal{M}^*_{N,\ell}$ for every positive integer $N$.
\end{theorem}



This article is organized as follows.
In Section~2, we recall PCF varieties and the convergence criterion of Brock, Elkies and Jordan, and some basic facts on the Farey graph that we need; we also prove two lemmas on PICF expansions of $\sqrt{m}$.
Section~3 and Section~4 are devoted to the proofs of \cref{thm:main:1,thm:main:2}, respectively.

\section{Preliminaries}
In this section, we collect the definitions and lemmas needed for the proofs.
\subsection{PCF varieties}
Let $m$ be a non-square positive integer.
For each pair of positive integers $(N,\ell)$, 
an $(N,\ell)$-type {\it PCF variety} for $\sqrt{m}$ is an affine variety whose integral points correspond to $(N,\ell)$-type periodic continued fractions with value $\pm\sqrt{m}$ (see \cref{BEJ_basic_prop}).
We briefly recall the definition (see \cite[Section 3]{BrockElkiesJordan2021} for details).
For $c \in \C$, we define
\begin{equation*}
    M(c)=
    \begin{pmatrix}
        c & 1 \\
        1 & 0
    \end{pmatrix}.
\end{equation*}
We write $M(c_1,...,c_n)=M(c_1)\cdots M(c_n)$ for $c_1,...,c_n \in \C$.
For a tuple of variables $(y_1,...,y_N,x_1,...,x_{\ell})$, we define
\begin{align*}
    E(y_1,...,y_N,x_1,...,x_{\ell})&=M(y_1,..., y_{N})M(x_1,..., x_{\ell})M(y_1,..., y_N)^{-1} \\
    &=\begin{pmatrix}
        E_{11} & E_{12} \\
        E_{21} &  E_{22}
    \end{pmatrix}.
\end{align*}
An $(N,\ell)$-type PCF variety for $\sqrt{m}$ is defined by the equations
\begin{equation}\label{PCF_conditions}
    \begin{cases}
        E_{11}-E_{22}=0, \\
        E_{12}-mE_{21}=0,
    \end{cases}
\end{equation}
and is denoted by $V(\sqrt{m})_{(N,\ell)}$. 

\begin{proposition}[{\cite[Section 4]{BrockElkiesJordan2021}}]\label{BEJ_basic_prop}
    Let $(b_1,...,b_N, a_1,...,a_{\ell}) \in V(\sqrt{m})_{(N,\ell)}(\Z)$.
    If the periodic continued fraction $[b_1,...,b_N,\overline{a_1,...,a_{\ell}}]$ converges, then the value of the continued fraction is either $\sqrt{m}$ or $-\sqrt{m}$.
\end{proposition}
Brock, Elkies, and Jordan gave the following criterion for the convergence of periodic continued fractions.
\begin{proposition}[{\cite[Theorem 4.3]{BrockElkiesJordan2021}}]\label{BEJ_criteria}
    Let $E=M(b_1,...,b_N)M(a_1,...,a_{\ell})M(b_1,...,b_N)^{-1}$.
    A continued fraction $[b_1,...,b_N,\overline{a_1,...,a_{\ell}}]$ converges if and only if the following three conditions hold:
    \begin{itemize}
        \item[(i)] $E\neq \pm \sqrt{-1}^{\ell}I$.
        \item[(ii)] $M(a_{j+1},...,a_{j+\ell})_{21}\neq 0$ or $|M(a_{j+1},...,a_{j+\ell})_{22}|\leq 1$ for all $0 \leq j \leq \ell-1$.
        \item[(iii)] $\Tr(E)^2 \not\in \R$ or $(-1)^{\ell}\Tr(E)^2<0$ or $4\leq (-1)^{\ell}\Tr(E)^2$.
    \end{itemize}
    Moreover, if $\lambda$ denotes the eigenvalue of $E$ with $|\lambda|\geq 1$,
    then
    \begin{equation}\label{BEJ_criteria_value}
        \frac{\lambda-E_{22}}{E_{21}}=[b_1,...,b_N,\overline{a_1,...,a_{\ell}}].
    \end{equation}
\end{proposition}

\subsection{Farey graph}
The Farey graph $\mathcal{F}$ has vertex set $V=\Q \cup \{\infty:=1/0\}$ and edge set
\begin{equation*}
    E=\left\{\left(\frac{p}{q},\frac{r}{s}\right)\mid \frac{p}{q},\frac{r}{s} \in V,\ |ps-rq|=1\right\},
\end{equation*} 
where we assume that the vertices in $\Q$ are written in lowest terms.
The group $GL_2(\Z)$ acts on $\mathcal{F}$ by linear fractional transformations.
Since $M(c)x=c+1/x$, we have $M(c_1,...,c_n)\infty=[c_1,...,c_n]$.
The following is immediate from the definition. 
\begin{proposition}\label{Farey_lem}
    Let $p/q, r/s \in \Q$ be adjacent vertices, namely, $|ps-rq|=1$.
    Then the open interval between $p/q$ and $r/s$ contains no integer.
\end{proposition}
A {\it path} of length $n$ in $\mathcal{F}$ is a sequence
\begin{equation*}
    x_0\to x_1 \to \cdots \to x_n,
\end{equation*}
in which consecutive vertices are adjacent; vertices may repeat.
The following is well known (see \cite[Theorem 3.1]{BHS}); we include a proof for the convenience of the reader.
\begin{lemma}\label{ICF_Farey}
    A rational number $x$ has a finite ICF expansion of length $n$
    if and only if there exists a path from $\infty$ to $x$ of length $n$ in $\mathcal{F}$.
\end{lemma}
\begin{proof}
    If $x=[c_1,...,c_n]$,
    then
    \begin{equation*}
        \infty \rightarrow M(c_1)\infty \rightarrow M(c_1,c_2)\infty \rightarrow \cdots \rightarrow M(c_1,...,c_n)\infty =x
    \end{equation*}
    is a path of length $n$.
    Conversely, suppose that there exists a path
    \begin{equation*}
        \infty \rightarrow x_1 \rightarrow \cdots \rightarrow x_n=x
    \end{equation*}
    in $\mathcal{F}$.
    Since the vertices adjacent to $\infty$ are exactly the integers, $c_1=x_1$ is an integer and $x_1=M(c_1)\infty$.
    Suppose that we have found integers $c_2,...,c_i$ ($i<n$) such that $x_i=M(c_1,c_2,...,c_i)\infty$.
    Since $x_i$ and $x_{i+1}$ are adjacent, $\infty =M(c_1,...,c_i)^{-1}x_i$ and $M(c_1,...,c_i)^{-1}x_{i+1}$ are also adjacent.
    Therefore, $c_{i+1}:=M(c_1,...,c_i)^{-1}x_{i+1}$ is an integer.
    Thus we obtain
    \begin{equation*}
        x=x_n=M(c_1,...,c_n)\infty=[c_1,...,c_n].
    \end{equation*}
\end{proof}

\subsection{Properties of ICFs}
\begin{lemma}\label{pell_fICF_lem}
    Let $\ell$ be a positive integer.
    Let $(u,v)\in \Z^2$ with $v\neq 0$ be a solution of the equation $x^2-my^2=(-1)^{\ell}$.
    If $u/v$ has an ICF expansion $u/v=[c_0,...,c_{\ell-1}]$ of length $\ell$,
    then there exist $c'_0,...,c'_{\ell}\in\Z$ such that $\sqrt{m}=[c'_0,\overline{c'_1,...,c'_{\ell}}]$.
\end{lemma}
\begin{proof}
    If $\ell=1$, then $u/v=[c_0]$, so after replacing $(u,v)$ by $(-u,-v)$ if necessary, we have $v=1$ and $u=c_0$.
    Then we have $m=c_0^2+1$, and it is well known that $\sqrt{m}=[\sgn(uv)c_0,\overline{2\sgn(uv)c_0}]$ (see, e.g., \cite[Proposition 3.1]{KanamuraYoshizaki}). 
    This proves the case $\ell=1$, so we may assume $\ell\geq 2$.   
    We set
    \begin{equation*}
        C=M(c_1,...,c_{\ell-1})=
        \begin{pmatrix}
            \alpha & \gamma \\
            \beta & \delta
        \end{pmatrix}.
    \end{equation*}
    Since $u/v=[c_0,...,c_{\ell-1}]$, we have
    \begin{equation*}
        \frac{v}{u-c_0v}=[c_1,...,c_{\ell-1}],
    \end{equation*}
    and since both fractions are in lowest terms, $(\alpha,\beta)=\pm(v,u-c_0v)$.
    Replacing $(u,v)$ by $(-u,-v)$ if necessary, we may assume that $\alpha=v,\qquad \beta=u-c_0v$.

    We put
    \begin{equation*}
        c_{\ell}=c_0+\frac{u-\gamma}{v}
    \end{equation*}
    and claim that $c_{\ell}$ is an integer and satisfies the equation
    \begin{equation}\label{pell_fICF_eq_1}
        M(c_1,...,c_{\ell})=M(c_0)^{-1}
        \begin{pmatrix}
            u & mv \\
            v & u
        \end{pmatrix}
        M(c_0)
        =
        \begin{pmatrix}
            u+c_0v & v \\
            (m-c_0^2)v & u-c_0v
        \end{pmatrix}
    \end{equation}

    Reducing $\det C=(-1)^{\ell-1}$ modulo $v$, we obtain
    \begin{equation*}
        -\gamma u \equiv(-1)^{\ell-1} \pmod v.
    \end{equation*}
    On the other hand, since $u^2-mv^2=(-1)^{\ell}$, we have $u^2\equiv (-1)^{\ell} \pmod v$.
    Thus, we have $\gamma\equiv u \pmod v$ and $c_{\ell}\in \Z$.

    We have
    \begin{equation}\label{pell_fICF_eq_2}
        M(c_1,...,c_{\ell})=CM(c_{\ell})
        =\begin{pmatrix}
            u+c_0v & v \\
            \ast & u-c_0v
        \end{pmatrix}.
    \end{equation}
    The right-hand sides of (\ref{pell_fICF_eq_1}) and (\ref{pell_fICF_eq_2}) have the same first row, the same second column, and the same determinant. 
    Since $v\neq 0$, their remaining lower-left entries also coincide.

    Next, we check the convergence criterion in \cref{BEJ_criteria} for $[c_0,\overline{c_1,...,c_{\ell}}]$.
    We set $E=M(c_0)M(c_1,...,c_{\ell})M(c_0)^{-1}$.
    Condition (i) follows from $E\neq \pm I$.
    For Condition (ii), if $M(c_{j+1},...,c_{j+\ell})_{21}= 0$, then we have
    \begin{equation*}
        \det M(c_{j+1},...,c_{j+\ell})=M(c_{j+1},...,c_{j+\ell})_{11}M(c_{j+1},...,c_{j+\ell})_{22}=(-1)^{\ell}.
    \end{equation*}
    Thus we have $|M(c_{j+1},...,c_{j+\ell})_{22}|=1$, and (ii) follows.
    Since $u\neq 0$ we have $\Tr(E)^2=4u^2\geq 4$, so Condition (iii) holds.
    Hence, by \cref{BEJ_basic_prop}, the value of $[c_0,\overline{c_1,...,c_{\ell}}]$ is $\pm\sqrt{m}$;
    if it is $-\sqrt{m}$, we replace each $c_i$ by $-c_i$.
\end{proof}
\begin{lemma}\label{negative_PCF}
    If $\sqrt{m}=[b_1,...,b_N,\overline{a_1,...,a_{\ell}}]$, then we have
    \begin{equation*}
        -\sqrt{m}=[b_1,...,b_N,\overline{0,-a_{\ell},...,-a_{1},0}].
    \end{equation*}
\end{lemma}
\begin{proof}
    We show (1) that $(b_1,...,b_N,0,-a_{\ell},...,-a_1,0) \in V(\sqrt{m})_{(N,\ell+2)}(\Z)$, (2) that this PICF converges, and (3) that its value is $-\sqrt{m}$.
    
    For (1), let $B=M(b_1)\cdots M(b_N)$ and $A=M(a_1)\cdots M(a_{\ell})$.
    Then there exist $u, v \in \Z$ such that
    \begin{equation*}
        BAB^{-1}=
        \begin{pmatrix}
            u & mv \\
            v & u
        \end{pmatrix},
    \end{equation*}
    where $v\neq 0$ by \cite[Corollary 4.4]{BrockElkiesJordan2021}.
    We set $E=BAB^{-1}$ and 
    \begin{equation*}
        E'=BM(0,-a_{\ell},...,-a_1,0)B^{-1}.
    \end{equation*}
    Since
    \begin{align*}
        A^{-1}=M(0,-a_{\ell},...,-a_1,0),
    \end{align*}
    we have
    \begin{equation*}
        E'=E^{-1}=(-1)^{\ell}
        \begin{pmatrix}
            u & -mv \\
            -v & u
        \end{pmatrix}.
    \end{equation*}
    Hence $E'$ satisfies (\ref{PCF_conditions}), that is, $(b_1,...,b_N,0,-a_{\ell},...,-a_1,0)\in V(\sqrt{m})_{(N,\ell+2)}(\Z)$.

    For (2),
    we check the convergence criterion in \cref{BEJ_criteria}.
    Condition (i) follows from $v\neq 0$,
    Condition (ii) follows similarly to the proof of \cref{pell_fICF_lem},
    and Condition (iii) holds since $\Tr(E')^2=4u^2$ is a non-zero integer.

    For (3), the eigenvalue $\lambda$ of $E$ with $|\lambda|\geq 1$ is $\lambda=u+\sgn(uv)v\sqrt{m}$.
    Applying (\ref{BEJ_criteria_value}) to the original expansion $\sqrt{m}=[b_1,...,b_N,\overline{a_1,...,a_{\ell}}]$, we have
    \begin{equation*}
        \sqrt{m}=\frac{\lambda-u}{v}=\sgn(uv)\sqrt{m},
    \end{equation*}
    and hence $\sgn(uv)=1$.
    Therefore, the eigenvalue $\lambda'$ of $E'$ with $|\lambda'|\geq 1$ is $\lambda'=(-1)^{\ell}u+(-1)^{\ell}v\sqrt{m}$, and by (\ref{BEJ_criteria_value}), we have
    \begin{align*}
        [b_1,...,b_N,\overline{0,-a_{\ell},...,-a_1,0}]&=\frac{\lambda'-E'_{22}}{E'_{21}} \\
        &=\frac{(-1)^{\ell}u+(-1)^{\ell} v\sqrt{m}-(-1)^{\ell}u}{(-1)^{\ell}(-v)} \\
        &=-\sqrt{m}.
    \end{align*}

\end{proof}

\section{Proof of the main theorem}
\begin{proof}[Proof of \cref{thm:main:1}]
    For each $\ell$, repeating the operation
    \begin{equation*}
        [b_1,\overline{a_1,...,a_{\ell}}]=[b_1,a_1,\overline{a_2,...,a_{\ell},a_1}]
    \end{equation*}
    shows that $\mathcal{M}_{1,\ell}\subset \mathcal{M}_{N,\ell}$.
    We prove the reverse inclusion.

    We set $A=M(a_1,...,a_{\ell})$, $B=M(b_1,...,b_N)$, and $E=BAB^{-1}$.
    Then, by the definition of the PCF variety, we have
    \begin{equation*}
        E=
        \begin{pmatrix}
            u & mv \\
            v & u
        \end{pmatrix}
    \end{equation*}
    for some $u,v\in \Z$ ($v\neq 0$).
    Since $\det E=\det BAB^{-1}=(-1)^{\ell}$, $(u,v)$ is a solution of the equation $x^2-my^2=(-1)^{\ell}$.
    Thus, by \cref{pell_fICF_lem}, it suffices to prove that $u/v$ has a finite ICF expansion of length $\ell$.
    Moreover, it suffices to find an expansion of length at most $\ell$, since an expansion of length $\ell'<\ell$ can be lengthened by
    \begin{equation*}
        [c_1,...,c_{\ell'}]=[c_1,...,c_{\ell'}-1,1].
    \end{equation*}
    By \cref{ICF_Farey}, it therefore suffices to find a path in $\mathcal{F}$ from $\infty$ to $u/v$ of length at most $\ell$.

    For each $k\in \Z$, by extending $a_{i+\ell}=a_{i}$ ($i \in \Z$), we put
    \begin{equation*}
        \begin{cases}
            x_k=BM(a_1,...,a_k)\infty & k>0, \\
            x_0=B\infty,& \\
            x_k=B(M(a_{\ell-r_k+1},...,a_{\ell})M(a_1,...,a_{\ell})^{d_k})^{-1}\infty & k<0,
        \end{cases}
    \end{equation*}
    where $d_k$ and $r_k$ are integers satisfying $|k|=\ell d_k+r_k$ ($1\leq r_k \leq \ell$).
    Then we have
    \begin{equation*}
        x_k=
        \begin{cases}
            [b_1,...,b_N,a_1,...,a_k] & k>0\\
            [b_1,...,b_N,0,-a_{\ell},...,-a_1,...,-a_{\ell},...,-a_{\ell-r_k+1},0].
        \end{cases}
    \end{equation*}

    A direct computation shows that
    \begin{equation*}
        x_{k+\ell}=BAB^{-1}x_k
    \end{equation*}
    for each $k\in \Z$.

    First, we suppose that $x_k=\infty$ for some $k$.
    Then we have 
    \begin{equation*}
        x_{k+\ell}=BAB^{-1}\infty=\frac{u}{v}.
    \end{equation*}
    Thus we obtain a path from $\infty$ to $u/v$ of length $\ell$
    \begin{equation*}
        \infty=x_k \rightarrow x_{k+1} \rightarrow \cdots \rightarrow x_{k+\ell}=\frac{u}{v}, 
    \end{equation*}
    as required.

    Next, suppose that $x_k\neq \infty$ for all $k\in \Z$.
    Then $\lim_{k\to \infty}x_k=\sqrt{m}$ and, by \cref{negative_PCF}, $\lim_{k\to -\infty}x_k=-\sqrt{m}$.
    Moreover, $x_k$ and $x_{k+1}$ are adjacent in $\mathcal{F}$ for each $k$.
    Therefore, we have
    \begin{equation*}
        -\sqrt{m}\cdots \leftarrow x_{-2} \leftarrow x_{-1} \leftarrow x_0 \rightarrow x_1 \rightarrow x_2 \rightarrow \cdots \sqrt{m}.
    \end{equation*}
    Since $-\sqrt{m}<-1<\sqrt{m}$, \cref{Farey_lem} shows that there exists $s \in \Z$ such that $x_s=-1$.
    Here we have
    \begin{equation*}
        x_{s+\ell}=BAB^{-1}x_s=E(-1)=\frac{-u+mv}{-v+u},
    \end{equation*}
    and we claim that $x_{s+\ell}\geq 1$.
    Indeed, as shown in the proof of \cref{negative_PCF}, we have $\sgn(uv)=1$, and hence $u/v>0$.
    Since
    \begin{equation*}
        \left(\frac{u}{v}\right)^2=m+\frac{(-1)^\ell}{v^2},
    \end{equation*}
    we have $u/v\ge1$.
    In the present case $u/v\neq1$, since otherwise $x_{s+\ell}=E(-1)=\infty$, we have $u/v>1$.
    On the other hand, since $(u/v)^2 \leq m + 1/v^2 \leq ((m+1)/2)^2$ (note that $|v| \geq 2$ if $m = 2$), we have $u/v\leq(m+1)/2$.
    Thus we have
    \begin{equation*}
        x_{s+\ell}=E(-1)=\frac{m-u/v}{u/v-1}\geq \frac{m-(m+1)/2}{(m+1)/2-1}=1.
    \end{equation*}
    Therefore, again by \cref{Farey_lem}, there exists $s< t \leq s+\ell$ such that $x_t=1$.
    Since $x_s=-1$ and $x_t=1$, we obtain $t-s \geq 2$.
    Moreover, we have that $x_t$ and $x_s$ are adjacent to $\infty$, and hence $Ex_s$ is adjacent to $E\infty$.
    Thus, we have a path from $\infty$ to $u/v$ 
    \begin{equation*}
        \infty \rightarrow 1=x_t \rightarrow x_{t+1} \rightarrow \cdots \rightarrow x_{s+\ell} =Ex_s \rightarrow E\infty=\frac{u}{v},
    \end{equation*}
    whose length is $\ell +s -t +2\leq \ell$.
\end{proof}

\section{Non-degenerate expansions with short periods}
The proof of \cref{thm:main:1} does not in general preserve non-degeneracy, since the finite ICF obtained from a path in $\mathcal{F}$ may contain zero partial quotients.
For $\ell\leq 3$, however, we can choose the finite ICF so that the resulting periodic expansion is non-degenerate.
\begin{proof}[Proof of \cref{thm:main:2}]
The inclusion $\mathcal{M}^*_{1,\ell}\subset \mathcal{M}^*_{N,\ell}$ follows by repeating the period, so it suffices to prove $\mathcal{M}_{N,\ell}\subset \mathcal{M}^*_{1,\ell}$.
The case $\ell=1$ follows from the proof of \cref{cor:main:1}.

Let $\ell=2$ or $3$, and let
\begin{equation*}
    \sqrt m=[b_1,\ldots,b_N,\overline{a_1,\ldots,a_\ell}].
\end{equation*}
Let $u,v$ be as in the proof of \cref{thm:main:1}, let $r$ be the minimum length of a finite ICF expansion of $u/v$, and write
\begin{equation*}
    \frac{u}{v}=[c_0,...,c_{r-1}].
\end{equation*}
By the proof of \cref{thm:main:1}, we have $r\leq\ell$.

Suppose first that $\ell=2$. Since
\begin{equation*}
    \left(\frac{u}{v}\right)^2=m+\frac{1}{v^2}
\end{equation*}
and $\sgn(uv)=1$, we have $u/v>1$. If $r=1$, namely $u/v=[c_0]$, then $c_0>1$, and $[c_0]=[c_0-1,1]$ has no zero partial quotients.
If $r=2$ and $c_0c_1=0$, then $u/v=[0,c_1]=1/c_1$ or $u/v=[c_0,0]=\infty$, a contradiction.
Hence, in either case, $u/v=[c_0,c_1]$ with $c_0c_1\ne0$.
In the notation of the proof of \cref{pell_fICF_lem}, $C=M(c_1)$, so $\gamma=1$, and after replacing $(u,v)$ by $(-u,-v)$ if necessary, we have
\begin{equation*}
    v=c_1,\qquad u-c_0v=1.
\end{equation*}
Hence
\begin{equation*}
    c_2=c_0+\frac{u-1}{v}=2c_0\ne0.
\end{equation*}
Therefore the resulting $(1,2)$-type PICF expansion is non-degenerate.

Now suppose that $\ell=3$.
If $r=1$, then $c_0=u/v$ is a positive integer, so $|v|=1$ and $m=c_0^2+1$.
Thus
\begin{equation*}
    \sqrt m=[c_0,\overline{2c_0}]
      =[c_0,\overline{2c_0,2c_0,2c_0}],
\end{equation*}
which is a non-degenerate $(1,3)$-type expansion.

We next show that $r\neq 2$. Suppose that $r=2$ and $u/v=[c_0,c_1]$.
As in the proof of \cref{pell_fICF_lem}, after changing the signs of $u$ and $v$ if necessary, we have
\begin{equation*}
    v=c_1,\qquad u-c_0v=1.
\end{equation*}
Hence $u\equiv1\pmod v$. Since $u^2-mv^2=-1$, we also have $u^2\equiv-1\pmod v$, and therefore $v\mid2$.
The minimality of $r$ implies $|v|\neq 1$, so $|v|=2$.
This is impossible, since $u^2\equiv -1 \mod 4$ has no solution.
It remains to consider $r=3$, namely, $u/v=[c_0,c_1,c_2]$.
By the minimality of $r$, $c_1c_2\neq0$. Let $c_3$ be the integer constructed in the proof of \cref{pell_fICF_lem}.
We claim that $c_3\neq0$. Otherwise, after changing the signs of $u$ and $v$ if necessary, equation (\ref{pell_fICF_eq_1}) gives
\begin{equation*}
    M(c_1,c_2,0)-uI
    =
    M(c_0)^{-1}
    \begin{pmatrix}
    0&mv\\
    v&0
    \end{pmatrix}
    M(c_0).
\end{equation*}
Since $M(c_0)\in GL_2(\mathbb Z)$, every entry of the right-hand side is divisible by $v$.
On the other hand,
\begin{equation*}
    M(c_1,c_2,0)
    =
    \begin{pmatrix}
    c_1&c_1c_2+1\\
    1&c_2
    \end{pmatrix},
\end{equation*}
so the $(2,1)$-entry of the left-hand side is $1$.
Hence $|v|=1$, which would make $u/v$ an integer, contradicting $r=3$.
Thus $c_3\neq0$, and the resulting $(1,3)$-type PICF expansion is non-degenerate.
\end{proof}    

\cref{thm:main:2} naturally leads to the following question.

\begin{question}
    Does the conclusion of Theorem~\ref{thm:main:2} hold for every $\ell$?
    That is, if $\sqrt{m}$ has an $(N,\ell)$-type PICF expansion, does it also have a non-degenerate $(1,\ell)$-type PICF expansion?
    Equivalently, do we have $\mathcal{M}_{1,\ell}=\mathcal{M}^*_{1,\ell}$ for every $\ell$?
    An affirmative answer would imply $\mathcal{M}^*_{1,\ell}=\mathcal{M}^*_{N,\ell}$ for all $N$ and $\ell$.
\end{question}
The argument above relies essentially on the assumption $\ell\leq3$, and does not appear to extend directly to larger periods.

\section*{Declaration of AI use}
The author used ChatGPT (GPT-5.6 Sol, OpenAI) and Claude (Opus 5.5, Anthropic) as tools for exploring possible approaches to the proof of the main theorem and for English language editing.
All mathematical arguments and proofs presented in this article have been carefully verified by the author, who takes full responsibility for the content of the article.

\section*{Acknowledgements}
The author would like to thank Yoshinori Kanamura for his valuable comments on an earlier draft of this article.
The author also wishes to express his heartfelt gratitude to his wife, Mana Minami, whom he married while this work was in progress, for her constant support and encouragement.

\bibliographystyle{plain}
\bibliography{references}

\end{document}

%% file: preamble.tex
\usepackage[top=30truemm,bottom=30truemm,left=30truemm,right=30truemm]{geometry} 
\usepackage{amssymb}
\usepackage{amsthm}
\usepackage{amsmath}
\usepackage{color}
\usepackage[driverfallback=dvips]{hyperref}
\usepackage{amsrefs}
\usepackage{cleveref}
\usepackage{tikz}
\usepackage{mdframed}
\usepackage{cases}
\usepackage[mathlines,pagewise]{lineno}

\newcommand{\ctext}[1]{\raise0.2ex\hbox{\textcircled{\scriptsize{#1}}}}

\newcommand{\Q}{\mathbb{Q}}
\newcommand{\R}{\mathbb{R}}

\newcommand{\Z}{\mathbb{Z}}
\newcommand{\C}{\mathbb{C}}

\newcommand{\Tr}{\text{Tr}}
\newcommand{\sgn}{\text{sgn}}

\theoremstyle{definition}
 \newtheorem{theorem}{Theorem}[section]
 \crefname{theorem}{Theorem}{Theorems}
 \newtheorem{proposition}[theorem]{Proposition}
 \crefname{proposition}{Proposition}{Propositions}
 \newtheorem{lemma}[theorem]{Lemma}
 \crefname{lemma}{Lemma}{Lemmas}
 \newtheorem{corollary}[theorem]{Corollary}
 \crefname{corollary}{Corollary}{Corollaries}
 \newtheorem{conjecture}[theorem]{Conjecture}
 \crefname{conjecture}{Conjecture}{Conjectures}
 \newtheorem{question}[theorem]{Question}
 \crefname{question}{Question}{Questions}
 
 \crefname{problem}{Problem}{Problems}
 
 \crefname{remark}{Remark}{Remarks}

\theoremstyle{definition} 
 
 \crefname{definition}{Definition}{Definitions}
 
 \crefname{example}{Example}{Examples}
 
 \crefname{caution}{Caution}{Cautions}
 
 \crefname{equation}{formula}{formulas}

\AddToHook{env/proposition/begin}{\crefalias{theorem}{proposition}}
\AddToHook{env/lemma/begin}{\crefalias{theorem}{lemma}}
\AddToHook{env/corollary/begin}{\crefalias{theorem}{corollary}}
\AddToHook{env/conjecture/begin}{\crefalias{theorem}{conjecture}}
\AddToHook{env/question/begin}{\crefalias{theorem}{question}}
\AddToHook{env/problem/begin}{\crefalias{theorem}{problem}}
\AddToHook{env/remark/begin}{\crefalias{theorem}{remark}}
\AddToHook{env/definition/begin}{\crefalias{theorem}{definition}}
\AddToHook{env/example/begin}{\crefalias{theorem}{example}}
\AddToHook{env/caution/begin}{\crefalias{theorem}{caution}}